\documentclass[11pt,a4 paper, one side]{article} 
\usepackage{tikz}
\usepackage{amsmath,amssymb,latexsym}
\usepackage{xcolor}
\usepackage{hyperref}
\usepackage{graphicx}
\usepackage{epstopdf}
\usepackage{enumerate}
\usepackage[utf8]{inputenc}
\usepackage[T1]{fontenc}
\usepackage{amsmath}
\usepackage[leftcaption]{sidecap}
\usepackage{amssymb}
\numberwithin{equation}{section}
\newtheorem{thm}{Theorem}
\newtheorem{defn}{Definition}

\numberwithin{thm}{section}
\numberwithin{defn}{section}
\numberwithin{prop}{section}
\usepackage{graphicx}
\begin{document}
	\begin{center}
		\textbf{\Large{The impact of Pseudo-Projective Curvature Tensor in $\epsilon$-Trans-Sasakian Manifold admitting Semi-Zamkovoy Connection}}\\
		\bigskip
		$\text{Aparna Verma}^{*1} \quad \text{Keshav Godani}^2$\\
		$\text{Marut Nandan Tripathi}^3 \quad
	\text{Santosh Kumar Vishwakarma}^4$\\
	$\text{Centre for Advanced Studies, AKTU, Lucknow}^{1}$\\
	$\text{Aligarh Muslim University, Aligarh }^{2}$\\
	$\text{Madan Mohan Malviya Univeristy of Technology, Gorakhpur, India}^{3}$\\
	$\text{Maa Pateshwari Devi Rajkiya Engineering College, Gonda, India}^{4}$\\
	$\text{dr.aparna@cas.res.in}^{*1}$
	\end{center}
	\begin{abstract}
		In this paper we investigate some properties of $\epsilon$-Trans Sasakian manifolds with respect to Semi-Zamkovoy connection. At first we study Pseudo-Projective flat, quasi-pseudo projectively flat and $\phi$-pseudo-projectively flat $\epsilon$-trans sasakian manifolds admitting Semi-zamkovoy connection. Further, we characterize generalised pseudo projectively $\phi$-recurrent $\epsilon$-trans sasakian manifolds along with some more curvature properties of $\epsilon$-trans sasakian manifolds with respect to semi-zamkovoy connection.
	\end{abstract}
	\section{Introduction}
	The notion of Zamkovoy connection was introduced by S. Zamkovoy in 2009, as a canonical paracontact connection whose torsion is the obstruction of a para contact manifold to be a para-Sasakian manifold. He further showed that the torsion of this connection vanishes exactly when the structure is para-Sasakian and also computed the gauze transformation of its scalar curvature. Later, this connection was studied by various researchers, within the framework of para-Kenmotsu manifolds, Sasakian manifolds and LP-Sasakian manifolds etc. The Zamkovoy connection is defined as,
	\begin{equation}
		\nabla^*_X Y=\nabla_X Y+(\nabla_X \eta)(Y)\xi-\eta(Y)\nabla_X \xi+\eta(X)\phi Y
	\end{equation}
	for all $X,Y\in \chi(M)$, where $\nabla$ is the Levi-Civita connection and $\nabla^*$ is the Zamkovoy connection and $\chi(M)$ is the set of all smooth vector fields on $M$.\\
	\\	
	In this paper, we introduce the Semi-Zamkovoy connection, defined by
	\begin{equation}
		\nabla^*_X Y=\nabla_X Y+(\nabla_X \eta)(Y)\xi-\eta(Y)\nabla_X \xi
	\end{equation}
	for all $X,Y\in \chi(M)$, where $\nabla$ is the Levi-Civita connection and $\nabla^*$ is the Semi-Zamkovoy connection and $\chi(M)$ is the set of all smooth vector fields on $M$.\\
	\\
	The pseudo-projective curvature tensor on Riemannian manifold was introduced by B.Prasad in 2002. Also, H.G.Nagaraja and G.Somashekhara showed that every pseudo-projectively flat and pseudo-projective semi-symmetric Sasakian manifolds are locally isomorphic to unit sphere. The Pseudo-Projective curvature tensor $\bar{P}^{*}$ of rank $3$ is given by
	\begin{multline}
		\bar{P}^{*}(X,Y)Z= aR(X,Y)Z + b[S(Y,Z)X-S(X,Z)Y]\\ +cr[g(Y,Z)X-g(X,Z)Y]
	\end{multline}
	for all $X,Y,Z \in \chi(M)$, where $\chi(M)$ denotes set of all vector fields on the manifold $M$. Here, the non-zero constants $a,b$ and $c$ are related as
	\begin{equation}
		c=-\frac{1}{n}\{\dfrac{a}{n-1}+b\}
	\end{equation}
	and $r$ is  the scalar curvature, $R$ denotes the Riemannian curvature tensor of type $(1,3)$, $S$ denotes the Ricci Tensor of type $(0,2)$ and $g$ is a Riemannian metric.
	\section{Preliminaries}
	A $(2n+1)$-dimensional smooth Riemannian manifold $(M,g)$ is said to be an $\epsilon$-almost contact metric manifold if it admits a (1,1) tensor field $\phi$, a characterstic vector field $\xi$, a global 1-form $\eta$ and an indefinite metric $g$ on $M$ satisfying the following relations
	\begin{equation}
		\phi^2=-X+\eta(X)\xi
	\end{equation} 
	\begin{equation}
		\eta(\xi)=1, \eta\circ\phi=0, \phi \xi=0
	\end{equation} 	
	\begin{equation}
		g(\xi,\xi)=\epsilon, \eta(X)=\epsilon g(X,\xi)
	\end{equation}
	\begin{equation}	
		g(\phi X,Y)=-g(X,\phi Y)
	\end{equation} 
	\begin{equation}
		g(\phi X,\phi Y)=g(X,Y)-\epsilon \eta(X) \eta(Y)
	\end{equation}
	for all $X,Y\in \chi(M)$\cite{UC08}.\\ The Structure vector field $\xi$ is space-like when $\epsilon=0$ and time-like when $\epsilon=-1$.
	Also an $\epsilon$-almost contact metric manifold is called $\epsilon$-Trans Sasakian manifold if 
	\begin{align}
		(\nabla_X \phi)Y=\alpha\{g(X,Y)\xi-\epsilon\eta(Y)X\}+\beta\{g(\phi X,Y)\xi-\epsilon\eta(Y)\phi X\}
	\end{align}
	for some smooth functions $\alpha$ and $\beta$ on $M$.	Now we assume that the manifold $M$ is a $3$-dimensional $\epsilon$-Trans-Sasakian manifold. An $\epsilon$-contact metric manifold $M$ of dimension $3$ is a $\epsilon$-Trans-Sasakian manifold if and only if
	\begin{align}
		\nabla_X \xi=\epsilon[-\alpha \phi X + \beta (X-\eta(X)\xi) ]
	\end{align}
	and
	\begin{align}
		(\nabla_X \eta)Y=\beta[g(X,Y)-\epsilon\eta(X)\eta(Y)]-\alpha g(\phi X,Y)
	\end{align}
	In an $\epsilon$-Trans-Sasakian Manifold, following relations holds \cite{UC03}
	\begin{align} 
		\nonumber	R(X,Y)\xi&=(\epsilon^2 \alpha^2-\epsilon^2 \beta^2)\{\eta(Y)X-\eta(X)Y\}-\epsilon(\alpha X)\phi Y-\epsilon X \beta \phi^2 Y\\
		&+2\alpha\beta\epsilon^2\{\eta(Y)\phi X-\eta(X)\phi Y\}+\epsilon(\alpha Y)\phi X+\epsilon Y \beta \phi^2 X\\
		\nonumber	R(\xi,X)\xi&=(\alpha^2 \epsilon^2-\beta^2\epsilon^2-\epsilon\xi\beta)\phi^2X\\
		& \text{if} \quad (\alpha \xi + 2\alpha\beta\epsilon)=0
	\end{align}
	\begin{align}
		\nonumber S(X,Y)&= [\frac{r}{2}-(\epsilon\alpha^2-\epsilon^2\beta^2-\epsilon\xi \beta)]g(X,Y)\\
		\nonumber &-[\frac{r}{2}-3(\epsilon\alpha^2-\epsilon^2\beta^2)+(\epsilon\xi \beta)]\eta(X)\eta(Y)\\
		&-[\epsilon Y\beta+(\phi Y)\alpha]\eta(X) -[\epsilon X\beta +(\phi X)\alpha]\eta(Y)
	\end{align}
	for all $X,Y\in \chi(M)$, $S$ denotes the Ricci Tensor, $R$ is the curvature tensor of $M$.
	\section{Semi Zamkovoy Connection on $\epsilon$-Trans-Sasakian Manifold}
	In this section, we will study some geometrical properties of a 3-dimensional Trans-Sasakian manifold $M$ admitting Zamkovoy connection. Firstly we establish the relations between the Riemannian curvature tensors and Ricci tensors of $M$ with respect to the Levi-Civita connection and the Zamkovoy connection\cite{Z09}\cite{Z2018}.\\
	\quad \quad Using equations (2.9) and (2.10) in (1.1), a 3-dimensional $\epsilon$-Trans-Sasakian manifold admits the Semi Zamkovoy connection $M$ as follows
	\begin{align}
		\nabla^*_X Y&=\nabla_X Y-\alpha g(\phi X,Y)\xi+\beta g(X,Y)\xi+ \epsilon\alpha\eta(Y)\phi X-\epsilon\beta \eta(Y)X
	\end{align}
	Also we can write
	\begin{align}
		\nabla_X Y&={\nabla}^*_X Y+\alpha g(\phi X,Y)\xi-\beta g(X,Y)\xi-\epsilon\alpha\eta(Y)\phi X+\epsilon\beta \eta(Y)X
	\end{align}
	for all $X,Y\in \chi(M)$, where $\nabla$ is the Levi-Civita connection on $M$.
	\\
	Again, in a 3-dimensional $\epsilon$-Trans-Sasakian Manifold, the Riemannian curvature tensor $R^*$ of $M$ with respect to the Semi-Zamkovoy connection $\nabla^*$ is defined by
	\begin{equation}
		R(X,Y)Z=\nabla_X \nabla_Y Z - \nabla_Y \nabla_X Z - \nabla_{[X,Y]} Z
	\end{equation}
	\begin{equation}
		R^*(X,Y)Z=\nabla^*_X \nabla^*_Y Z - \nabla^*_Y \nabla^*_X Z - \nabla^*_{[X,Y]} Z
	\end{equation}
	for all $X,Y,Z \in \chi(M)$. From (2.1)-(2.8) and (3.2), we have
	\begin{multline}
		\nabla^*_X \nabla^*_Y Z	 = \nabla_X \nabla_Y Z  + \alpha
		\begin{Bmatrix}
			-g(\phi \nabla_X Y,Z)\xi - g(\phi Y,\nabla_X Z)\xi \\
			+ \epsilon\nabla_XZ\eta(\phi Y) +\epsilon\eta(Z)\phi\nabla_XY\\
			-g(\phi X,\nabla_YZ)\xi + \epsilon\nabla_YZ\eta(\phi X)
		\end{Bmatrix}\\
		+\beta \begin{Bmatrix}
			g(\nabla_XY,Z)+g(Y,\nabla_XZ\xi)\\
			-\epsilon\nabla_XZ\eta(Y)-\epsilon\eta(Z)\nabla_XY\\
			+g(X,\nabla_YZ)\xi-\epsilon\nabla_YZ\eta(X) 
		\end{Bmatrix}\\
		+\alpha^2\begin{Bmatrix}
			-g(g(X,Y)\xi,Z)\xi+\epsilon g(\eta(Y)X,Z)\xi-\epsilon g(\phi X,Z)\phi Y\\
			+\epsilon g(X,Y)\eta(Z)\xi -\epsilon^2\eta(Y)\eta(Z)X+g(\phi X,g(\phi Y,Z)\xi)\xi\\
			-\epsilon g(\phi X,\eta(Z)\phi Y)\xi-\epsilon g(\phi Y,Z)\eta(\xi)\phi X+\epsilon^2\eta(Z)\eta(\phi Y)\phi X
		\end{Bmatrix}\\
		+\beta^2\begin{Bmatrix}
			-\epsilon g(X,Z)Y+\epsilon^2\eta(X)\eta(Z)Y\\
			+g(X,g(Y,Z)\xi)\xi+\epsilon g(X,\eta(Z)Y)\xi\\
			-\epsilon g(Y,Z)\eta(\xi)X+\epsilon^2\eta(Y)\eta(Z)X
		\end{Bmatrix}\\
		+\alpha\beta\begin{Bmatrix}
			-g(g(\phi X,Y)\xi,Z)\xi+\epsilon g(\eta(Y)\phi X,Z)\xi+\epsilon g(X,Z)\phi Y\\
			-\epsilon^2\eta(X)\eta(Z)\phi Y+\epsilon g(\phi X,Y)\eta(Z)\xi+\epsilon^2\eta(Y)\eta(Z)\phi X\\
			+ \epsilon g(\phi X,Z)Y-g(X,g(\phi Y,Z)\xi)\xi+\epsilon g(X,\eta(Z)\phi Y)\xi\\
			-g(\phi X,g(Y,Z)\xi)\xi+\epsilon g(\phi X,\eta(Z)Y)\xi+\epsilon g(Y,Z)\eta(\xi)\phi X\\
			-\epsilon^2\eta(Y)\eta(Z)\phi X-\epsilon g(\phi Y,Z)\eta(\xi)X-\epsilon^2\eta(Z)\eta(X)\phi Y
		\end{Bmatrix}
	\end{multline}	
	and 
	\begin{multline}
		\nabla_{[X,Y]}Z = \nabla^*_{[X,Y]}Z - \beta g([X,Y],Z)\xi + \alpha g(\phi [X,Y],Z)\xi \\- \alpha \epsilon \eta(Z)\phi [X,Y] + \epsilon \beta \eta(Z)[X,Y]	
	\end{multline}	
	Using (3.5) and (3.6) in (3.4), we obtain the Riemannian Curvature Tensor $R^*$ of $M$ with respect to the Semi-Zamkovoy connection $\nabla^*$ as
	\begin{multline}
		R^*(X,Y)Z = R(X,Y)Z + \alpha^2\begin{Bmatrix}
			\epsilon g(X,Z)\eta(Y)\xi -\epsilon g(Y,Z)\eta(X)\xi\\
			+2\epsilon g(\phi Y,Z)\phi X-2\epsilon g(\phi X,Z)\phi Y\\
			+\epsilon^2\eta(X)\eta(Z)Y-\epsilon^2\eta(Y)\eta(Z)X
		\end{Bmatrix}\\
		+\alpha\beta\begin{Bmatrix}
			+2\epsilon^2\eta(Y)\eta(Z)\phi X - 2\epsilon^2 \eta(X)\eta(Z)\phi Y\\
			+2\epsilon g(\phi X,Z)Y-2\epsilon g(\phi Y,Z)X
		\end{Bmatrix}
	\end{multline}
	where 	
	\begin{equation}
		R(X,Y)Z = \nabla_X\nabla_Y Z - \nabla_Y\nabla_X Z - \nabla_{[X,Y]}Z
	\end{equation}
	is the Riemannian curvature tensor of Levi-Civita connection $\nabla$. Equation (3.7) is the relation between Riemannian curvature tensors with respect to Semi-Zamkovoy connection $\nabla^*$ and Levi-Civita connection $\nabla$.\\
	Consequently we will get the following results:
	\begin{align}
		R^*(X,Y)\xi&=R^*(\xi,X)\xi=0\\
		\nonumber S^*(Y,Z)&=S(Y,Z) - \epsilon^3 \alpha^2g(Y,Z) - \epsilon^2\alpha^2(1+n)\eta(Y)\eta(Z) \\
		\nonumber &+2\alpha^2\epsilon g(Y,Z) + \alpha^2\eta(Y)\eta(Z)\\
		\nonumber Q^*Y&=  QY -\epsilon^3\alpha^2Y - \epsilon^2\alpha^2(1+n)\eta(Y)\xi + 2\alpha^2\epsilon Y\\
		&+\alpha^2\eta(Y)\xi \\
		r^*&= r - \epsilon^2\alpha^2(1+n) +\alpha^2\\
		S^*(Y,\xi)&=S^*(\xi,Y)=Q^*\xi=0
	\end{align}
	for all $X,Y \in \chi(M) $.\\
	\section{Pseudo-Proejctively flat and $\xi$-Pseudo-Projectively flat $\epsilon$-Trans-Sasakian manifold with respect to Semi-Zamkovoy connection}
	The pesudo-projective curvature tensor ($\bar{P}^{*}$) with respect to Semi-Zamkovoy connetion in a $(2n+1)$-dimensional $\epsilon$-Trans-Sasakian manifold $M$ is given by
	\begin{multline}
		\bar{P}^*(X,Y)Z= aR^*(X,Y)Z + b[S^*(Y,Z)X-S^*(X,Z)Y]\\ +cr^*[g(Y,Z)X-g(X,Z)Y]
	\end{multline}
	for all $X,Y,Z \in \chi(M)$, where the non-zero constants $a,b$ and $c$ are related as
	\begin{equation}
		c=-\frac{1}{n}\begin{Bmatrix}
			\dfrac{a}{n-1}+b
		\end{Bmatrix}
	\end{equation}
	and $r^*$ is  the scalar curvature with respect to Semi-Zamkovoy connection, $R^*(X,Y)Z$ denotes the Riemannian curvature tensor with respect to Semi-Zamkovoy connection of type $(1,3)$, $S^*$ denotes the Ricci tensor with respect to Semi-Zamkovoy connection of type $(0,2)$ and $g$ is a Riemannian metric.
	\begin{defn}
		A $(2n+1)$-dimensional $\epsilon$-Trans-Sasakian manifold $M$ is said to be pseudo-projectively flat with respect to Semi-Zamkovoy connection if
		$$\bar{P}^*(X,Y)Z=0,$$ for all $X,Y,Z \in \chi(M)$.
	\end{defn}
	\begin{defn}
		A $(2n+1)$-dimensional $\epsilon$-Trans-Sasakian manifold $M$ is said to be $\xi$-pseudo-projectively flat with respect to Semi-Zamkovoy connection if
		$$\bar{P}^*(X,Y)\xi=0,$$ for all $X,Y,Z \in \chi(M)$.
	\end{defn}
	\begin{thm}
		A pseudo-projectively flat $\epsilon$-Trans-Sasakian manifold with respect to Semi-Zamkovoy connection is an $\eta$-Einstein manifold.
	\end{thm}
	\textbf{Proof:} Let us consider a pseudo-projectively flat $\epsilon$-Trans Sasakian manifold $M$ with respect to Semi Zamkovoy connection, i.e., $\bar{P}^*(X,Y)Z=0.$ In view of (4.1), we have
	\begin{align}
		\nonumber0= aR^*(X,Y)Z &+ b[S^*(Y,Z)X-S^*(X,Z)Y]\\ 
		&+cr^*[g(Y,Z)X-g(X,Z)Y]
	\end{align}
	Taking inner product of (4.3) with a vector field $V$, we have
	\begin{align}
		\nonumber 0= ag(R^*(X,Y)Z,V) &+ b[S^*(Y,Z)g(X,V)-S^*(X,Z)g(Y,V)]\\ &+cr^*[g(Y,Z)g(X,V)-g(X,Z)g(Y,V)]
	\end{align}
	for all $X,Y,Z,V$ on $M$. Taking an orthonormal frame field of $M$ and contracting (4.4) over $X$ and $V$, we obtain
	\begin{equation}
		S^*(Y,Z)= -\dfrac{cr^*(n-1)}{a+b(n-1)}g(Y,Z)
	\end{equation}
	using (3.10) and (4.5), we get
	\begin{multline}
		S(Y,Z)= \begin{Bmatrix}
			\frac{1}{n}(r-\alpha^2\epsilon^2(1+n)+\alpha^2)+\dfrac{\alpha^2\epsilon^3-2\alpha^2\epsilon}{a+b(n-1)}
		\end{Bmatrix}g(Y,Z)\\
		-\alpha^2\epsilon^2(1+n)\eta(Y)\eta(Z)-\alpha^2\eta(Y)\eta(Z)
	\end{multline}
	We can write
	\begin{multline}
		S(Y,Z)= A g(Y,Z)-\alpha^2\epsilon^2(1+n)\eta(Y)\eta(Z) -\alpha^2\eta(Y)\eta(Z)
	\end{multline}
	where $A = \begin{Bmatrix}
		\frac{1}{n}(r-\alpha^2\epsilon^2(1+n)+\alpha^2)+\dfrac{\alpha^2\epsilon^3-2\alpha^2\epsilon}{a+b(n-1)}
	\end{Bmatrix}$\\
	\\
	which shows that $M$ is an $\eta$-Einstein manifold.
	\begin{thm}
		A $(2n+1)$-dimensional $\epsilon$-Trans-Sasakian manifold $M$ cannot be $\xi$-pseudo-projectively flat with respect to Semi-Zamkovoy connection if $r\neq \alpha^2\epsilon^2(1+n)-\alpha^2$.
	\end{thm}
	\textbf{Proof:} If an $\epsilon$-Trans-Sasakian manifold $M$ be $\xi$-pseudo-projectively flat with respect to Semi-Zamkovoy connection, i.e., $\bar{P}^*(X,Y)\xi=0,$ for all vector fields $X,Y$ on $M$, then from (4.1), we get
	\begin{multline}
		0= aR^*(X,Y)\xi + b[S^*(Y,\xi)X-S^*(X,\xi)Y]\\ +cr^*[g(Y,\xi)X-g(X,\xi)Y]
	\end{multline}
	Using (3.7),(3.9),(3.10) and (3.13) in (4.7), we have
	\begin{equation}
		c\{r-\alpha^2\epsilon^2(1+n)+\alpha^2\}\frac{1}{\epsilon}\{\eta(Y)X-\eta(X)Y\}=0
	\end{equation}
	Now, if $r\neq \alpha^2\epsilon^2(1+n)-\alpha^2$, then $\eta(Y)X=\eta(X)Y$, which is not admissible in $M$.
	\section{Quasi-Pseudo-Projectively Flat $\epsilon$-Trans-Sasakian Manifold with respect to Semi-Zamkovoy Connection}
	\begin{defn}
		A $(2n+1)$-dimensional $\epsilon$-Trans-Sasakian manifold $M$ is said to be quasi-pseudo-projectively flat with respect to Semi-Zamkovoy connection if $$g(\bar{P}^*(\phi X,Y)Z,\phi V)=0,$$ for all $X,Y,Z,V \in \chi(M)$.
	\end{defn}
	\begin{thm}
		If a $(2n+1)$-dimensional $\epsilon$-Trans-Sasakian manifold $M$ is quasi-pseudo-projectively flat with respect to Semi-Zamkovoy connection, then $M$ is an $\eta$-Einstein manifold, provided $a-b(1-n) \neq 0$.
	\end{thm}
	\textbf{Proof:} In view of (4.1), we have
	\begin{align}
		\nonumber g(\bar{P}^*(X,Y)Z,V)= &ag(R^*(X,Y)Z,V)\\ 
		\nonumber &+ b[S^*(Y,Z)g(X,V)-S^*(X,Z)g(Y,V)]\\ &+cr^*[g(Y,Z)g(X,V)-g(X,Z)g(Y,V)]
	\end{align}
	Replacing vector fields $X$ by $\phi X$ and $V$ by $\phi V$, we get
	\begin{align}
		\nonumber g(\bar{P}^*(\phi X,Y)Z,\phi V)= &ag(R^*(\phi X,Y)Z,\phi V)\\ 
		\nonumber &+ b[S^*(Y,Z)g(\phi X,\phi V)-S^*(\phi X,Z)g(Y,\phi V)]\\ &+cr^*[g(Y,Z)g(\phi X,\phi V)-g(\phi X,Z)g(Y,\phi V)]
	\end{align}
	Since we know that, $g(\bar{P}^*(\phi X,Y)Z,\phi V)=0,$, so we have
	\begin{align}
		\nonumber ag(R^*(\phi X,Y)Z,\phi V)= &b[S^*(\phi X,Z)g(Y,\phi V)-S^*(Y,Z)g(\phi X,\phi V)]\\ 
		&+cr^*[g(\phi X,Z)g(Y,\phi V)-g(Y,Z)g(\phi X,\phi V)]
	\end{align}
	Now using equations (3.7) and (3.10), we get
	\begin{align}
		\nonumber aR(\phi X,Y,Z, \phi V) = &b\begin{Bmatrix}
			S(\phi X,Z)g(Y,\phi V) - \epsilon^3\alpha^2g(\phi X,Z)g(Y,\phi V)\\
			+2\alpha^2\epsilon g(\phi X,Z)g(Y,\phi V) \\+2\alpha\beta(1-n)\epsilon g(\phi^2X,Z)g(Y,\phi V)
		\end{Bmatrix}\\
		\nonumber&-b \begin{Bmatrix}
			S(Y,Z)g(\phi X,\phi V) -\epsilon^3\alpha^2g(Y,Z)g(\phi X,\phi V)\\
			-\epsilon^2\alpha^2(1+n)\eta(Y)\eta(Z)g(\phi X,\phi V)\\
			+2\alpha^2\epsilon g(Y,Z)g(\phi X,\phi V) + \alpha^2\eta(Y)\eta(Z)g(\phi X,\phi V)\\
			+2\alpha\beta(1-n)\epsilon g(\phi Y,Z)g(\phi X,\phi V)
		\end{Bmatrix}\\
		\nonumber &+cr^*\{g(\phi X,Z)g(Y,\phi V)-g(Y,Z)g(\phi X,\phi V)\}\\
		\nonumber &+a\alpha^2\begin{Bmatrix}
			\epsilon g(Y,Z)\eta(X)\eta(V)-\epsilon g(X,Z)\eta(Y)\eta(V)\\
			+2\epsilon g(\phi X,Z)g(V,\phi Y)-2\epsilon g(\phi Y,Z)g(V,\phi X)\\
			+\epsilon^2\eta(Y)\eta(Z)g(X,V)-\epsilon^2\eta(X)\eta(Z)g(Y,V)
		\end{Bmatrix}\\
		&+\alpha\beta\begin{Bmatrix}
			2\epsilon^2 \eta(X)\eta(Z)g(V,\phi Y)-2\epsilon^2\eta(Y)\eta(Z)g(V,\phi X) \\
			+2\epsilon g(\phi Y,Z)g(X,V)-2\epsilon g(\phi X,Z)g(Y,V)
		\end{Bmatrix}
	\end{align}
	for all vector fields $X,Y,Z,V$ on $M$. Now Contracting (5.4) over $X$ and $V$, we get
	\begin{align}
		\nonumber \{a-b(1-n)\}S(Y,Z)= &\begin{Bmatrix}
			\epsilon^3\alpha^2b(n-1) +2\epsilon\alpha^2\{b(1-n)-a\}\\
			+2 a\alpha\beta\epsilon-cr^*(1-n) 
		\end{Bmatrix}g(Y,Z)\\
		&+\{\epsilon^2\alpha^2n\{b(1+n)+a\}+bn\alpha^2\}\eta(Y)\eta(Z)
	\end{align}
	We can write
	\begin{align}
		S(Y,Z)= A g(Y,Z) + B \eta(Y)\eta(Z)
	\end{align}
	where $ A = \begin{Bmatrix}
		\dfrac{\epsilon^3\alpha^2b(n-1) +2\epsilon\alpha^2\{b(1-n)-a\}+2a\alpha\beta\epsilon-cr^*(1-n)}{a-b(1-n)} 
	\end{Bmatrix}$ \\
	\\
	and $B = \{\dfrac{\epsilon^2\alpha^2n\{b(1+n)+a\}+bn\alpha^2}{a-b(1-n)}\}$ \\
	\\
	Therefore, clearly from (5.6) $M$ is an $\eta$-Einstein manifold.
	\section{$\phi$-Pseudo-Projectively flat $\epsilon$-Trans-Sasakian manifold with respect to Semi-Zamkovoy Connection}
	\begin{defn}
		A $(2n+1)$-dimensional $\epsilon$-Trans-Sasakian manifold $M$ is said to be $\phi$-pseudo-projectively flat with respect to Semi-Zamkovoy connection if $$g(\bar{P}^*(\phi X,\phi Y)\phi Z,\phi V)=0,$$ for all $X,Y,Z,V \in \chi(M)$.
	\end{defn}
	\begin{thm}
		If a $(2n+1)$-dimensional $\epsilon$-Trans-Sasakian manifold $M$ is $\phi$-pseudo-projectively flat with respect to Semi-Zamkovoy, then $M$ is an $\eta$-Einstein manifold provided that
	\end{thm}
	\textbf{Proof:} In view of (4.1), we have
	\begin{align}
		\nonumber g(\bar{P}^*(X,Y)Z,V)= &ag(R^*(X,Y)Z,V)\\ 
		\nonumber &+ b[S^*(Y,Z)g(X,V)-S^*(X,Z)g(Y,V)]\\ &+cr^*[g(Y,Z)g(X,V)-g(X,Z)g(Y,V)]
	\end{align}
	Replacing vector fields $X$ by $\phi X$, $Y$ by $\phi Y$, $Z$ by $\phi Z$ and  $V$ by $\phi V$, we get
	\begin{align}
		\nonumber g(\bar{P}^*(\phi X,\phi Y)\phi Z,\phi V)= &ag(R^*(\phi X,\phi Y)\phi Z,\phi V)\\ 
		\nonumber &+ b[S^*(\phi Y,\phi Z)g(\phi X,\phi V)-S^*(\phi X,\phi Z)g(\phi Y,\phi V)]\\ &+cr^*[g(\phi Y,\phi Z)g(\phi X,\phi V)-g(\phi X,\phi Z)g(\phi Y,\phi V)]
	\end{align}
	Since we know that, $g(\bar{P}^*(\phi X,\phi Y)\phi Z,\phi V)=0,$, so we have
	\begin{align}
		\nonumber ag(R^*(\phi X,\phi Y)\phi Z,\phi V)= &b[S^*(\phi X,\phi Z)g(\phi Y,\phi V)-S^*(\phi Y,\phi Z)g(\phi X,\phi V)]\\ 
		&+cr^*[g(\phi X,\phi Z)g(\phi Y,\phi V)-g(\phi Y,\phi Z)g(\phi X,\phi V)]
	\end{align}
	Now using equations (3.7) and (3.10), we get
	\begin{align}
		\nonumber aR(\phi X,\phi Y,\phi Z, \phi V) = &b\begin{Bmatrix}
			S(\phi X,\phi Z)g(\phi Y,\phi V) - \epsilon^3\alpha^2g(\phi X,\phi Z)g(\phi Y,\phi V)\\
			+2\alpha^2\epsilon g(\phi X,\phi Z)g(\phi Y,\phi V) \\+2\alpha\beta(1-n)\epsilon g(\phi^2X,\phi Z)g(\phi Y,\phi V)
		\end{Bmatrix}\\
		\nonumber&-b \begin{Bmatrix}
			S(\phi Y,\phi Z)g(\phi X,\phi V) -\epsilon^3\alpha^2g(\phi Y,\phi Z)g(\phi X,\phi V)\\
			+2\alpha^2\epsilon g(\phi Y,\phi Z)g(\phi X,\phi V)\\
			+2\alpha\beta(1-n)\epsilon g(\phi \phi Y,\phi Z)g(\phi X,\phi V)
		\end{Bmatrix}\\
		\nonumber &+cr^*\{g(\phi X,\phi Z)g(\phi Y,\phi V)-g(\phi Y,\phi Z)g(\phi X,\phi V)\}\\
		\nonumber &+a\alpha^2\begin{Bmatrix}
			+2\epsilon g(\phi X,Z)g(V,\phi Y)-2\epsilon g(\phi Y,Z)g(V,\phi X)
		\end{Bmatrix}\\
		&+\alpha\beta\begin{Bmatrix}
			+2\epsilon g(\phi Y,Z)g(X,V)-2\epsilon g(\phi X,Z)g(Y,V)
		\end{Bmatrix}
	\end{align}
	for all vector fields $X,Y,Z,V$ on $M$. Now Contracting (6.4) over $X$ and $V$, we get
	\begin{multline*}
		\{a-b(1-n)\}S(\phi Y,\phi Z)=g(\phi Y,\phi Z)[b\epsilon^3\alpha^2(n-1)+2\alpha^2\epsilon\{b(1-n)+a\}+cr^*(1-n)]
	\end{multline*}
	We can write
	\begin{equation}
		S(\phi Y, \phi Z)= Ag(\phi Y, \phi Z)
	\end{equation}
	Where
	\begin{align*}
		A=\dfrac{b\epsilon^3 \alpha^2n(n-1)+2\alpha^2\epsilon n(a-b(n-1))-(r-\epsilon^2\alpha^2(1+n)+\alpha^2)(a+b(n-1))}{a+b(n-1)}
	\end{align*}
	Now, replacing $\phi Y$ by $Y$, and $\phi Z$ by $Z$ in (6.5), we get
	\begin{equation}
		S(Y,Z)=Ag(Y,Z)
	\end{equation}
	Now, clearly from equation (6.6), $M$ is Einstein manifold provided that $a+b(n-1)\neq0$.
	
	\section{Generalised Pseudo-Projectively $\phi$-Recurrent $\epsilon$-Trans-Sasakian Manifold with respect to Semi-Zamkovoy Connection}
	\begin{defn}
		A $(2n+1)$-dimensional $\epsilon$-Trans-Sasakian manifold $M$ is said to be generalised pseudo-projective $\phi$-recurrent with respect to Semi-Zamkovoy connection if 
		\begin{multline*}
			\phi^2(\nabla^*_W\bar{P}^*)(X,Y)Z = A(W)\bar{P}^*(X,Y)Z
			+B(W)[g(Y,Z)X-g(X,Z)Y] 
		\end{multline*}
		for all $X,Y,Z,W \in \chi(M)$, where $A$ and $B$ are 1-forms and $B$ in non-vaninshing such that $A(W)=g(W,\rho_1),B(W)=g(W,\rho_2)$. Here, $\rho_1$ and $\rho_2$ are vector fields associated with 1-forms $A$ and $B$ respectively.
	\end{defn}
	\begin{thm}
		In a generalised pseudo-projective $\phi$-recurrent $\epsilon$-Trans-Sasakian manifold admitting Semi-Zamkovoy connection, the associated 1-forms are related by $$B=\dfrac{\{r-\epsilon^2\alpha^2(1+n)+\alpha^2\}(a-b)}{n(n-1)}A$$
	\end{thm}
	\textbf{Proof:} Let $M$ be a generalised pseudo-projective $\phi$-recurrent $\epsilon$-Trans-Sasakian manifold with respect to Semi-Zamkovoy connection, then
	\begin{multline}
		\phi^2(\nabla^*_W\bar{P}^*)(X,Y)Z = A(W)\bar{P}^*(X,Y)Z
		+B(W)[g(Y,Z)X-g(X,Z)Y] 
	\end{multline}
	where the 1-forms are given by $A(W)=g(W,\rho_1),B(W)=g(W,\rho_2)$. Here, $\rho_1$ and $\rho_2$ are vector fields associated with 1-forms $A$ and $B$ respectively.\\
	Using (2.1) in (7.1), we have
	\begin{multline}
		-\nabla^*_W\bar{P}^*(X,Y)Z = -\eta((-\nabla^*_W\bar{P}^*)(X,Y)Z)\xi\\+A(W)\bar{P}^*(X,Y)Z
		+B(W)[g(Y,Z)X-g(X,Z)Y] 
	\end{multline}
	Taking the inner product of (7.2) with vector field $V$, we get
	\begin{multline}
		g(\nabla^*_W\bar{P}^*(X,Y)Z,V) = \eta((\nabla^*_W\bar{P}^*)(X,Y)Z)\eta(V)\\
		-A(W)g(\bar{P}^*(X,Y)Z,V)\\
		-B(W)[g(Y,Z)g(X,V)-g(X,Z)g(Y,V))] 
	\end{multline}
	Contracting (7.3) over $Y$ and $Z$, we get
	\begin{align}
		\nonumber	\{b+c(n-1)\}\nabla^*_Wr^*g(X,V)&=-(a-b)(\nabla^*_WS^*)(X,V)\\
		\nonumber	&+\{b+c(n-1)\}\nabla^*_Wr^*\eta(X)\eta(V)\\
		\nonumber	&-A(W)[(a-b)S^*(X,V)+r^*\{b+c(n-1)\}g(X,V)]\\
		&-B(W)(n-1)g(X,V)
	\end{align}
	Putting $X=\xi$ and using (3.10) and (3.12) in (7.4), we have
	\begin{equation}
		B(W)=\dfrac{\{r-\epsilon^2\alpha^2(1+n)+\alpha^2\}(a-b)}{n(n-1)}A(W)
	\end{equation}
	\section{$\epsilon$-Trans-Sasakian Manifold admitting Semi-Zamkovoy Connection and satisfying $\bar{P}^*(\xi,X).R^*=0$}
	\begin{thm}
		An $\epsilon$-Trans-Sasakian manifold $M$ admitting Semi-Zamkovoy connection and satisfying $\bar{P}^*(\xi,X).R^*=0$ is an $\eta$-Einstein manifold, where $\bar{P}^*$ and $R^*$ are pseudo-projective curvature tensor and riemannian curvature tensor with respect to Semi-Zamkovoy connection respectively.
	\end{thm}
	\textbf{Proof:} Consider an $\epsilon$-Trans-Sasakian manifold $M$ satisfying the condition
	\begin{equation}
		(\bar{P}^*(\xi,X).R^*)(Y,Z)V=0
	\end{equation}
	where $\bar{P}^*$ and $R^*$ are pseudo-projective curvature tensor and riemannian curvature tensor with respect to Semi-Zamkovoy connection respectively.\\
	Then we have,
	\begin{multline}
		0= \bar{P}^*(\xi,X)R^*(Y,Z)V-R^*(\bar{P}^*(\xi,X)Y,Z)V\\
		-R^*(Y,\bar{P}^*(\xi,X)Z)V-R^*(Y,Z)\bar{P}^*(\xi,X)V
	\end{multline}
	Replacing $Y$ by $\xi$ in (8.2), we get
	\begin{multline}
		0= \bar{P}^*(\xi,X)R^*(\xi,Z)V-R^*(\bar{P}^*(\xi,X)\xi,Z)V\\
		-R^*(\xi,\bar{P}^*(\xi,X)Z)V-R^*(\xi,Z)\bar{P}^*(\xi,X)V
	\end{multline}
	Using (3.9) in (8.3), we get
	\begin{equation}
		R^*(\bar{P}^*(\xi,X)\xi,Z)V=0
	\end{equation}
	Now, from (3.7), (4.1) and (8.4), we have
	\begin{equation}
		R^*(X,Z)V=0
	\end{equation}
	Taking inner product of (8.5) with vector field $W$, we get
	\begin{equation}
		g(R^*(X,Z)V,W)=0
	\end{equation}
	Now, contracting (8.6) over $X$ and $W$ and using (3.10), we get
	\begin{align}
		\nonumber S(Z,V) &= \epsilon^3 \alpha^2g(Z,V) +\epsilon^2\alpha^2(1+n)\eta(Z)\eta(V) \\
		\nonumber &-2\alpha^2\epsilon g(Z,V) - \alpha^2\eta(Z)\eta(V)
	\end{align}
	This proves the theorem.
	
\end{document}